\documentclass[11pt]{amsart}
\usepackage{amsmath,amssymb,amsthm}
\usepackage[margin=1.1in]{geometry}
\usepackage[colorlinks=true,linkcolor=blue,citecolor=blue,urlcolor=blue]{hyperref}

\newtheorem{theorem}{Theorem}
\newtheorem{lemma}[theorem]{Lemma}
\newtheorem{proposition}[theorem]{Proposition}
\theoremstyle{plain}
\newtheorem*{corollary*}{Corollary}
\newtheorem*{conjecture*}{Conjecture (Ottaviani)}
\theoremstyle{definition}
\newtheorem*{question*}{Question}

\newcommand{\C}{\mathbb{C}}
\newcommand{\N}{\mathbb{N}}
\newcommand{\PP}{\mathbb{P}}
\newcommand{\A}{\mathbb{A}}
\newcommand{\co}[1]{[#1]}
\title{A uniform bound for sums of powers of complex forms}

\author{Daniel Brosch}
\address{UiT The Arctic University of Norway, Troms\o, Norway}
\email{daniel.brosch@uit.no}

\author{Boris Shapiro}
\address{Department of Mathematics, Stockholm University, SE-106 91 Stockholm, Sweden}
\address{Department of MCS, Guangdong Technion--Israel Institute of Technology, 515063 Shantou,
Guangdong Province, China}
\email{shapiro@math.su.se}


\date{December 6, 2026}

\begin{document}

\begin{abstract}
Fr\"oberg, Ottaviani and Shapiro showed that a general complex form of degree $kd$ in $n$
variables is a sum of $k^{n-1}$ $k$-th powers of forms of degree $d$. We prove that every such
form has a representation of this kind. In particular, every binary form of degree $kd$ is a sum
of $k$ $k$-th powers of forms of degree $d$, which proves the upper bound in a conjecture of the
second author. As a consequence, the maximal and the generic $k$-ranks coincide beyond an
explicit degree threshold. For $n,k\ge 3$, and for $k=2$, $n\ge 4$, we exhibit a regular zero of the
power-sum map among the diagonal translates of a single form. A quadratic weight on two exponent
coordinates reduces the cancellation equation to a binomial on each unit square, and a
calculation on the boundary of the degree triangle shows that the differential is onto. Ternary
forms of even degree are written as determinants of $2\times 2$ matrices of forms, using a
regular preimage over a squarefree binary form. Binary forms are treated with the logarithmic
Kodaira dimension of the affine Fermat hypersurface. We discuss the gap between maximal and
generic ranks and ask for a conjecture on the maximal rank complementing Ottaviani's conjecture
on the generic rank.
\end{abstract}

\maketitle

\section{Introduction}

Write $R_j=\C[x_1,\dots,x_n]_j$ for the space of complex forms of degree $j$, and
$N_j=\dim R_j=\binom{n+j-1}{n-1}$. The \emph{maximal $k$-rank} $S_n(k,d)$ is the least $s$ such
that every form in $R_{kd}$ is a sum of $s$ $k$-th powers of forms in $R_d$, and the
\emph{generic $k$-rank} $g_n(k,d)$ is the least $s$ such that a general form in $R_{kd}$ is such a
sum. Clearly $g_n(k,d)\le S_n(k,d)$. For $d=1$ these are the generic and the maximal Waring
ranks. Fr\"oberg, Ottaviani and Shapiro~\cite{FOS} proved that $g_n(k,d)\le k^{n-1}$, with
equality for all sufficiently large $d$ at fixed $n,k$. Our main result shows that the same bound
holds for every form.

\begin{theorem}\label{thm:main}
Let $n,k,d$ be positive integers. Every $F\in R_{kd}$ has a representation
\[
F=\sum_{\nu=1}^{k^{n-1}} G_\nu^k,\qquad G_\nu\in R_d .
\]
In other words, $S_n(k,d)\le k^{n-1}$.
\end{theorem}

Before turning to the proof, we record what Theorem~\ref{thm:main} says about the gap between
the two ranks. The Corollary is proved in Section~\ref{sec:maxgen}.

\begin{corollary*}
Let $n,k\ge 1$. Then $S_n(k,d)=g_n(k,d)=k^{n-1}$ whenever
\begin{equation}\label{eq:threshold}
\bigl(k^{n-1}-1\bigr)N_d<N_{kd}.
\end{equation}
This holds for all $d\ge d_0(n,k)$, the least $d$ satisfying~\eqref{eq:threshold}, and in
particular for all $d\ge (n-1)^2(k-1)k^{n-2}-n+2$. For $k=2$ the same conclusion holds whenever
$2^{n-1}\le N_d$ and $(2^{n-1}-1)N_d-\binom{2^{n-1}-1}{2}<N_{2d}$.
\end{corollary*}

For binary forms $d_0(2,k)=k-1$, and the explicit bound is sharp. Further values are
$d_0(3,3)=16$, $d_0(3,4)=34$ and $d_0(4,3)=105$. For $k=2$ the second criterion gives
$S_n(2,d)=g_n(2,d)=2^{n-1}$ for $d\ge 3,21,76$ when $n=3,4,5$. The last two values are exactly
where the computer experiments of~\cite{FOS} found the generic number of squares to jump from
$2^{n-1}-1$ to $2^{n-1}$.

The dimension count behind the Corollary is expected to be the only obstruction. The following
conjecture was suggested by G.~Ottaviani in 2014~\cite[Conjecture~1.6]{FLOS18}; see
also~\cite[Conjecture~1.2]{LORS19}.

\begin{conjecture*}
For $n,k,d\ge 2$,
\[
g_n(k,d)=\begin{cases}
\min\bigl\{s\ge 1: sN_d-\binom{s}{2}\ge N_{2d}\bigr\}, & k=2,\\[2pt]
\min\bigl\{s\ge 1: sN_d\ge N_{kd}\bigr\}, & k\ge 3.
\end{cases}
\]
\end{conjecture*}

For $n=2$ the conjecture holds, with $g_2(k,d)=\lceil (kd+1)/(d+1)\rceil$
\cite[Theorem~2.3]{LORS19}. If it holds in general, then for $k\ge 3$ the generic $k$-rank
equals $k^{n-1}$ exactly when $d\ge d_0(n,k)$, and the Corollary describes precisely the range in
which $g_n(k,d)$ attains the bound of Theorem~\ref{thm:main}.

\emph{Binary forms.} In 2014 the second author conjectured that $S_2(k,d)=k$ for all $k$ and
$d$; see \cite[Conjecture~1.4]{LORS19}, \cite[Conjecture~1.9]{FLOS18},
\cite[pp.~17--18]{Sha17} and \cite[Conjecture~1]{BDOV20}. Related decompositions were studied
for general forms~\cite{FOS,LORS19} and for monomials~\cite{CO15}. For $d=1$ the conjecture is
classical: the maximal Waring rank of binary forms of degree $k$ equals $k$. For $k=2$ it is
elementary: factoring $F=GH$ with $\deg G=\deg H=d$ gives
$F=\bigl(\tfrac{G+H}{2}\bigr)^2+\bigl(\tfrac{i(G-H)}{2}\bigr)^2$. The upper bound
$S_2(k,d)\le k$ was proved for $(k,d)=(3,2)$ in \cite[Theorem~3.1]{LORS19}, and for
$(k,d)\in\{(3,3),(3,4),(4,2)\}$ in \cite[Theorem~1.6]{BDOV20}. On the other hand, Ferudun
\cite[Theorem~1.4]{Fer26} showed that $xy^{15}$ is a sum of six eighth powers of quadratic
forms, and Shitov~\cite{Shi26} proved that $S_2(8,2)\le 7$. Hence the equality $S_2(k,d)=k$
fails in general. Theorem~\ref{thm:main} for $n=2$ shows that the upper bound always holds.

\emph{Method.} For $n,k\ge 3$, and for $k=2$, $n\ge 4$, we find a form $G$ whose translates
under a diagonal group of order $k^{n-1}$ give a regular zero of the power-sum map. The
submersion theorem and homogeneity then cover every form. For $n=3$, $k=2$ such a regular zero
cannot exist, and we instead write every ternary form of even degree as a determinant
$AD-BC$, in the spirit of Carlini, Chiantini and Geramita~\cite{CCG}. For $n=2$ we use the
logarithmic Kodaira dimension~\cite{Iit77} of the affine Fermat hypersurface.

\section{The orbit criterion}

Let $T=\mu_k^{n-1}$ act diagonally on the first $n-1$ variables and fix $x_n$. In degree $kd$,
a character is indexed by a residue vector $\gamma\in\{0,\dots,k-1\}^n$ of weight $|\gamma|=ku$.
The first $n-1$ entries determine the last. Write $P_\gamma$ for the projection retaining
exponents congruent to $\gamma$ modulo $k$, and $V_\gamma=P_\gamma R_{kd}$.

\begin{lemma}\label{lem:orbit}
Suppose $P_\chi(G^k)=0$ for some character $\chi$ and some $G\in R_d$, and
\begin{equation}\label{eq:full}
P_\gamma\bigl(G^{k-1}R_d\bigr)=V_\gamma\quad\text{for every }\gamma .
\end{equation}
Then the conclusion of Theorem~\ref{thm:main} holds.
\end{lemma}

\begin{proof}
Character orthogonality gives
\[
\sum_{\xi\in T}\xi^{-\chi}G(\xi x)^k=|T|\,P_\chi(G^k)=0 .
\]
Absorb the weights into the summands using complex $k$-th roots. The differential of the sum
map at the resulting tuple has image $\sum_{\xi\in T}G(\xi x)^{k-1}R_d$, because the summands
can vary independently. This is the $T$-span of $G^{k-1}R_d$. Condition~\eqref{eq:full}
therefore makes the differential onto. The image contains a neighborhood of zero by the complex
submersion theorem. Scaling supplies every $F$.
\end{proof}

\section{Cancellation on a triangle of exponents}

Use $X=x_1$, $Y=x_2$, $Z=x_3+\dots+x_n$. For $k\ge 3$, $n\ge 3$ choose
$\chi=(k-1,k-1,2,0,\dots,0)$. For $k=2$, $n\ge 4$ choose $\chi=(1,1,1,1,0,\dots,0)$. Both
choices have weight $2k$ and first two residues $k-1,k-1$. Put
\[
\Delta_d=\{(a,b)\in\N^2:a+b\le d\},\qquad \N=\{0,1,\dots\},
\]
and take $\Delta_j=\emptyset$ if $j<0$. For a polynomial $g$ of degree at most $d$ in $X,Y$, let
$G=Z^dg(X/Z,Y/Z)$. A sufficient condition for cancellation is
\begin{equation}\label{eq:cancel}
\co{X^{ki+k-1}Y^{kj+k-1}}\,g^k=0\qquad\bigl((i,j)\in\Delta_{d-2}\bigr).
\end{equation}
Indeed, every monomial of residue $\chi$ has these first two exponents, with $i+j\le d-2$.

Let $w(a,b)=a^2+b^2$ and introduce a parameter $\tau$. We construct
\begin{align*}
g_\tau(X,Y)&=\sum_{(a,b)\in\Delta_d}\tau^{w(a,b)}c_{ab}(\tau)X^aY^b,\\
c_{ab}(0)&=\lambda^{ab},\qquad \lambda=-(k-1).
\end{align*}
For $0\le r,s<k$, the least possible sum of $k$ weights for exponents adding to
$(ki+r,kj+s)$, without imposing the triangle, is
\begin{equation}\label{eq:minweight}
W^{rs}_{ij}=k(i^2+j^2)+(2i+1)r+(2j+1)s .
\end{equation}
In each coordinate the minimizing integers differ by at most one, as follows by replacing any
pair $a<b-1$ by $a+1,b-1$. Thus every minimizing exponent belongs to the unit square with lower
left corner $(i,j)$.

\begin{lemma}\label{lem:family}
There are holomorphic functions $c_{ab}(\tau)$ near zero with the prescribed initial values
such that $g_\tau$ satisfies~\eqref{eq:cancel}.
\end{lemma}

\begin{proof}
Divide each equation of~\eqref{eq:cancel} by its power $\tau^{W^{k-1,k-1}_{ij}}$, treating the
$c_{ab}$ as independent variables. The resulting equations are polynomial in $\tau,c$. For
$(i,j)\in\Delta_{d-2}$, all four vertices of its square occur. Write $A,B,C,D$ for the
coefficients at offsets $(0,0),(1,0),(0,1),(1,1)$. Among $k$ factors, the first coordinate misses
its upper value once, and so does the second. The two misses can occur in the same factor or in
distinct factors. Hence the initial equation is
\[
kD^{k-2}\bigl(AD+(k-1)BC\bigr)=0 .
\]
The cross ratio $AD/(BC)=\lambda$ at the prescribed coefficients, on every square. The
derivative of the initial equation in its upper right entry is $kD^{k-2}A\neq 0$ there. Use all
upper right entries as unknowns and fix the two coordinate axes. Ordered by increasing $i+j$,
the Jacobian in those unknowns is lower triangular with this nonzero diagonal. The implicit
function theorem solves all the equations at once. For $d\le 1$ there are no equations.
\end{proof}

\section{The coefficient maps in two variables}

Write $S_\ell=\C[X,Y]_{\le\ell}$. For $0\le r,s<k$, put $u_0=\lceil (r+s)/k\rceil$. The following
maps will handle all $n$.

\begin{proposition}\label{prop:maps}
For all sufficiently small nonzero $\tau$, for every $0\le\ell\le d$ and every $r,s$, the map
\begin{equation}\label{eq:map}
S_\ell\longrightarrow \C^{\Delta_{\ell-u_0}},\qquad
h\longmapsto\Bigl(\co{X^{ki+r}Y^{kj+s}}\,g_\tau^{k-1}h\Bigr)_{(i,j)\in\Delta_{\ell-u_0}}
\end{equation}
is onto.
\end{proposition}

\begin{proof}
Use coefficient variables $h_{ab}$ by writing the multiplier as
$\sum_{(a,b)\in\Delta_\ell}\tau^{w(a,b)}\lambda^{ab}h_{ab}X^aY^b$. Divide row $(i,j)$ by
$\tau^{W^{rs}_{ij}}$. These scalings are invertible for $\tau\neq 0$ and the matrix extends to
$\tau=0$. We prove its limiting rows are independent.

\emph{Rows on complete squares.} By~\eqref{eq:minweight}, only four entries of the multiplier
can occur in each row. When all four vertices are available in both factors, put
\begin{align*}
W(P,Q)&=1+P+Q+\lambda PQ,\\
C_{ab}&=\co{P^aQ^b}\,W(P,Q)^{k-1},
\end{align*}
and set $C_{ab}=0$ outside its support. Record a row as a polynomial in two bookkeeping
variables $p,q$, putting the coefficient in column $(a,b)$ on the monomial $p^aq^b$. Up to a
nonzero row scalar the initial row at $(i,j)$ is
\begin{equation}\label{eq:rowpoly}
p^iq^jS(p,q),\qquad S=s_0+s_xp+s_yq+s_{xy}pq,
\end{equation}
where
\[
(s_0,s_x,s_y,s_{xy})=(C_{rs},C_{r-1,s},C_{r,s-1},\lambda C_{r-1,s-1}).
\]
Indeed, on that square the four initial coefficients of $g_\tau$, divided by $\lambda^{ij}$, are
$1,\lambda^j,\lambda^i,\lambda^{i+j+1}$. Absorbing $\lambda^j,\lambda^i$ in $P,Q$ leaves $W$.
The same scaling was used on the multiplier.

We will use that $s_0$ and $s_y$ cannot both vanish. With $m=k-1$,
\[
C_{rs}=\binom{m}{r}\co{Q^s}(1+Q)^{m-r}(1+\lambda Q)^r .
\]
For $s=0$ this is nonzero. The coefficients $h_j$ of the polynomial in $Q$ satisfy
\[
(j+1)h_{j+1}=\bigl(m-r+r\lambda-(1+\lambda)j\bigr)h_j+\lambda(m-j+1)h_{j-1},
\]
by logarithmic differentiation. Consecutive zeros within the indicated range propagate back to
$h_0=1$, a contradiction. In particular $S\neq 0$.

If $u_0=2$, all squares are complete. A linear dependence would give $SH=0$ in $\C[p,q]$ for a
polynomial $H$ of row coefficients, so $H=0$. If $u_0=0$, then $r=s=0$ and the only minimizing
choice uses vertex $(i,j)$ in every factor. The limiting matrix is diagonal with nonzero entries.

\emph{Rows on the last diagonal.} It remains to consider $u_0=1$, so $1\le r+s\le k$. Empty
targets can be discarded. Rows with $i+j\le\ell-2$ are complete. The last rows, with
$i+j=\ell-1$, have a common row polynomial $T(p,q)$ after extracting $p^iq^j$ and a nonzero
scalar. For $\ell<d$, only the multiplier lacks its upper right vertex, so
\[
T=s_0+s_xp+s_yq .
\]
For $\ell=d$, both $g_\tau$ and the multiplier lack that vertex. Extracting from
$(1+P+Q)^{k-1}$ gives, up to a nonzero common factor,
\[
T=a+rp+sq,\qquad a=k-r-s .
\]
A dependence on the rows now takes the form
\begin{equation}\label{eq:dep}
SH+TJ=0,
\end{equation}
with $\deg H\le \ell-2$ and $J$ homogeneous of degree $\ell-1$.
Here $T\neq 0$ in both cases. If $s_0\neq 0$, the lowest degree of $SH$ for nonzero $H$ is at
most $\ell-2$, whereas $TJ$ starts in degree at least $\ell-1$. This forces $H=J=0$. If $s_0=0$
and $\ell<d$, both $S$ and $T$ start in degree one, using $s_y\neq 0$. The same lowest-degree
argument applies.

For $\ell=d$, $s_0=0$, let $b=\co{P^rQ^s}W^k$. Counting how often the distinguished factor uses
the upper exponent in each coordinate gives
\begin{align*}
s_0+s_x+s_y+s_{xy}&=b,\\
s_x+s_{xy}=(r/k)b,\qquad s_y+s_{xy}&=(s/k)b .
\end{align*}
Equivalently, the latter two identities follow by differentiating $W^k$. If $b=0$, they force
all four coefficients to vanish, contrary to $s_y\neq 0$. Substituting $s_0=0$ yields
\[
S=(b/k)\bigl((k-s)p+(k-r)q-a\,pq\bigr).
\]
If $a=0$, both $S,T$ are homogeneous linear forms and the lowest-degree argument applies. If
$a>0$, $S$ is an irreducible inhomogeneous quadratic. Indeed, a factorization of this
polynomial of bidegree $(1,1)$ would separate $p$ and $q$, whereas its $2$-by-$2$ coefficient
matrix has determinant proportional to $-(k-r)(k-s)\neq 0$. Thus $S$ cannot divide $T$ or any
nonzero homogeneous binary polynomial $J$. Equation~\eqref{eq:dep} again forces $H=J=0$.

This proves full row rank at $\tau=0$ in every scaled matrix. One maximal minor for each of the
finitely many maps stays nonzero for sufficiently small $\tau$.
\end{proof}

\section{Passing to any number of variables}

\begin{lemma}\label{lem:lift}
Suppose $g\in S_d$ satisfies the surjectivity conclusion of Proposition~\ref{prop:maps}. Then
$G=Z^dg(X/Z,Y/Z)$ satisfies~\eqref{eq:full} for every $n\ge 3$.
\end{lemma}

\begin{proof}
Fix $\gamma$ with $|\gamma|=ku$, and set $r=\gamma_1$, $s=\gamma_2$. Then $ku\ge r+s$, so
$u\ge u_0$. Let $\psi$ be a linear functional on $V_\gamma$ which vanishes on
$P_\gamma(G^{k-1}R_d)$. We show $\psi=0$.

Write $U=(x_3,\dots,x_n)$ and $V=(x_3,\dots,x_{n-1})$, so that $(X,Y,V,Z)$ are independent
linear coordinates. For $(i,j)\in\N^2$ put
\[
N_{ij}=kd-(ki+r)-(kj+s),\qquad L_{ij}=d-u-i-j,
\]
and let $\psi_{ij}(f)=\psi\bigl(X^{ki+r}Y^{kj+s}f\bigr)$ for forms $f$ of degree $N_{ij}$ in $U$.
Only exponents $\eta\equiv(\gamma_3,\dots,\gamma_n)$ modulo $k$ matter, and $\psi_{ij}=0$ unless
$L_{ij}\ge 0$. For $|\alpha|=e\le d$ and $h\in S_{d-e}$, the form $V^\alpha Z^{d-e}h(X/Z,Y/Z)$
lies in $R_d$. Expanding gives
\begin{equation}\label{eq:pairing}
\psi\bigl(G^{k-1}V^\alpha Z^{d-e}h(X/Z,Y/Z)\bigr)
=\sum_{i,j}\co{X^{ki+r}Y^{kj+s}}\bigl(g^{k-1}h\bigr)\cdot
\psi_{ij}\bigl(V^\alpha Z^{N_{ij}-e}\bigr).
\end{equation}

\emph{Step 1: a row is determined by its values on $V^\alpha Z^{N-|\alpha|}$.} Fix $(i,j)$ with
$L=L_{ij}\ge 0$ and $N=N_{ij}$. The exponents $\eta$ of $U$ in the residue class have
$\eta_h=\gamma_h+k\beta_h$ for $3\le h\le n$ with $|\beta|=L$. The free coordinates
$\beta'=(\beta_3,\dots,\beta_{n-1})$ range over the integer simplex $|\beta'|\le L$. Divide the
coordinate at $\eta$ by the nonzero multinomial coefficient $\binom{N}{\eta}$. For $N\ge e$ the
normalized coefficient of $U^\eta$ in $V^\alpha Z^{N-e}$ is
\begin{equation}\label{eq:ratio}
\frac{\prod_{h=3}^{n-1}(\eta_h)_{\alpha_h}}{(N)_e},
\end{equation}
where $(v)_e=v(v-1)\cdots(v-e+1)$ denotes the falling factorial. This is the ratio of the two
multinomial coefficients obtained by expanding $Z^{N-e}$ and $Z^N$. As a function of $\beta'$,
the numerator is a polynomial with leading term $k^{e}\beta'^{\alpha}$. Hence these functions,
for $|\alpha|\le L$, span all polynomials of degree at most $L$ in $\beta'$. Polynomials of
degree at most $L$ realize every function on the simplex. Indeed, the point $\beta^0$ is
singled out by the polynomial
\[
\prod_{h}\prod_{t=0}^{\beta^0_h-1}\frac{\beta_h-t}{\beta^0_h-t}\cdot
\prod_{t=|\beta^0|+1}^{L}\frac{t-|\beta|}{t-|\beta^0|},
\]
which has degree $L$. Since $N\ge L\ge|\alpha|$, the products $V^\alpha Z^{N-|\alpha|}$ with
$|\alpha|\le L$ therefore span the residue class of degree $N$ modulo the other classes. If
$\psi_{ij}$ vanishes on all of them, then $\psi_{ij}=0$.

\emph{Step 2: induction on $e=|\alpha|$.} We show that
$\psi_{ij}(V^\alpha Z^{N_{ij}-e})=0$ whenever $e+i+j+u\le d$. Assume this for all smaller $e$.
If $e+i+j+u>d$, then every $\alpha'$ with $|\alpha'|\le L_{ij}$ has $|\alpha'|<e$, so
$\psi_{ij}=0$ by the induction hypothesis and Step~1. Now fix $(i_0,j_0)$ with
$e+i_0+j_0+u\le d$ and put $\ell=d-e$. Since $u\ge u_0$, the point $(i_0,j_0)$ lies in
$\Delta_{\ell-u_0}$. By Proposition~\ref{prop:maps} there is $h\in S_\ell$ whose coefficients
in~\eqref{eq:map} are $1$ at $(i_0,j_0)$ and $0$ at the other points of $\Delta_{\ell-u_0}$. In
the sum~\eqref{eq:pairing}, the rows with $i+j\le\ell-u$ lie in $\Delta_{\ell-u_0}$, and the
other rows have $\psi_{ij}=0$. The left side vanishes by assumption, so
$\psi_{i_0j_0}(V^\alpha Z^{N_{i_0j_0}-e})=0$.

By Steps~1 and~2, $\psi_{ij}=0$ for all $(i,j)$, hence $\psi=0$. These assertions also cover
$n=3$, with empty multi-indices $\alpha$.
\end{proof}

For the characters specified above, choose a small nonzero $\tau$ as in
Proposition~\ref{prop:maps}. Lemma~\ref{lem:family} gives $P_\chi(G^k)=0$, and
Lemma~\ref{lem:lift} gives~\eqref{eq:full}. Applying Lemma~\ref{lem:orbit} proves
Theorem~\ref{thm:main} whenever $n,k\ge 3$, and also when $k=2$, $n\ge 4$. The same $g_\tau$
works in every applicable dimension at fixed $k,d$.

\section{Four ternary squares}

For $n=3$, $k=2$, the assertion also follows from the two-product result of Carlini,
Chiantini and Geramita~\cite[Remark~5.4 in the arXiv version]{CCG}. We give an independent
proof, based on local surjectivity over a binary form.

\begin{lemma}\label{lem:det}
Let $f(x,y)$ be a squarefree binary form of degree $2d$, regarded as a ternary form in $x,y,z$.
At some preimage of $f$ the differential of
\[
R_d^4\longrightarrow R_{2d},\qquad (A,B,C,D)\longmapsto AD-BC
\]
is onto.
\end{lemma}

\begin{proof}
Factor $f=\prod_{j=1}^dp_jq_j$ into pairwise nonproportional binary linear factors, absorbing
its scalar into the factors. Take the linear matrices $M_i=B_1\cdots B_i$, where
\begin{align*}
B_j&=\begin{pmatrix}p_j&z\\0&q_j\end{pmatrix}\quad (j\text{ odd}),\\
B_j&=\begin{pmatrix}p_j&0\\z&q_j\end{pmatrix}\quad (j\text{ even}).
\end{align*}
Then $\det M_d=f$. Let $o=[0:0:1]$. Off $o$, at most one factor matrix is singular, since the
lines $p_j=0$, $q_j=0$ are distinct and all pass through $o$. Hence $M_{i-1}(P)$ is invertible
at every point $P\neq o$ of the lines $p_iq_i=0$. At $o$ the factors are the alternating matrix
units $E_{12},E_{21}$, so $M_{i}(o)$ is $E_{11}$ for even $i>0$ and $E_{12}$ for odd $i$.

Let $I_i$ be the ideal generated by the entries of $M_i$, with $M_0=1$. We claim
$(I_i)_{2i}=R_{2i}$. We use that two binary forms of degrees $a,b$ without common zero generate
all binary forms of degree at least $a+b-1$. Indeed, in degree $a+b-1$ the multiplication map
has source and target dimension $a+b$, and coprimality makes its kernel zero.

By induction, $M_i\operatorname{adj}(B_i)=p_iq_iM_{i-1}$ gives $p_iq_iR_{2i-2}\subset I_i$. For
odd $i$ the first column of $M_i$ is $p_i$ times the first column $c$ of $M_{i-1}$; let
$\ell=p_i$, $m=q_i$, and let $v=zc+q_ic'$ be the second column of $M_i$, where $c'$ is the
second column of $M_{i-1}$. For even $i$ exchange the roles of the two columns and of $p_i,q_i$.
The entries of $v$ have no common zero on the line $\ell=0$. Off $o$ this holds since
$M_{i-1}(P)$ is invertible and $(z,m)(P)\neq 0$. At $o$ the vector $v(o)$ is a nonzero column of
$M_{i-1}(o)$. Similarly the entries of $c$ have no common zero on the line $m=0$.

Let $F\in R_{2i}$. On the line $\ell=0$, the binary form $F$ of degree $2i$ is a combination of
the entries of $v$, of degree $i$, with binary multipliers of degree $i$. Lifting the
multipliers to ternary forms, we get $F-\lambda\cdot v=\ell F'$ with $F'\in R_{2i-1}$. On the
line $m=0$, the entries of $c$ have degree $i-1$, so similarly $F'-\mu\cdot c=mF''$ with
$F''\in R_{2i-2}$. Thus
\[
F=\lambda\cdot v+\mu\cdot\ell c+\ell mF''\in I_i ,
\]
since $\ell c$ is the other column of $M_i$. This proves the claim. The differential at $M_d$
has image $(I_d)_{2d}$, as required.
\end{proof}

Now let $F$ be a squarefree ternary form of degree $2d>0$. After a linear change of
coordinates, $F(1,0,0)=c\neq 0$. As a polynomial in $x$ over $\C[y,z]$, $F$ then has constant
leading coefficient $c$ and is squarefree. By Gauss's lemma it remains squarefree over
$\C(y,z)$, so its discriminant, the resultant of $F$ and $\partial F/\partial x$, is a nonzero
polynomial in $y,z$. Choose $(v_0,v_1)$ where it does not vanish. Then $F(t,v_0,v_1)$ is a
separable polynomial of degree $2d$ in $t$. Since $F(t,0,0)=ct^{2d}$ is not separable,
$(v_0,v_1)\neq 0$. Choose $(\alpha,\beta)$ with $v_0\beta-\alpha v_1\neq 0$ and substitute
$(y,z)\mapsto(v_0y+\alpha z,\,v_1y+\beta z)$. In the new coordinates
$f(x,y)=F(x,y,0)=F(x,v_0y,v_1y)$ has $2d$ pairwise nonproportional linear factors. In other
words, the line through $(1:0:0)$ and $(0:v_0:v_1)$ meets the curve $F=0$ transversely.

Lemma~\ref{lem:det} and the submersion theorem put a neighborhood of $f$ in the image of the
determinant map. This neighborhood contains $F(x,y,tz)$ for small nonzero $t$, since it depends
continuously on $t$ and equals $f$ at $t=0$. Substitute $z\mapsto z/t$ and undo the changes of
variables to write $F=AD-BC$. For an arbitrary nonzero $F$, extract its square factor:
$F=S^2F_1$ with $F_1$ squarefree. The factors of a form are forms, so $F_1$ has even degree and
the preceding argument applies, with the constant case immediate. Each product is the sum of
two squares over $\C$ by polarization, and the factor $S$ can be multiplied into each summand.

A regular zero of the four-square map is impossible in this dimension. A common projective zero
of the summands prevents the differential from spanning, and a basepoint-free cancelling tuple
would define a nonconstant morphism $\PP^2\to Q^2\simeq\PP^1\times\PP^1$. Every morphism
$\PP^2\to\PP^1$ is constant, since two plane forms of the same positive degree have a common
zero.

\section{Binary forms}

If $n=1$ or $k=1$, one summand suffices, and the case $n=k=2$ was settled in the
introduction. Let $n=2$, $k\ge 3$, and let
\[
Y=\Bigl\{(c_1,\dots,c_k)\in\A^k:\sum c_i^k=1\Bigr\}.
\]
There is a point $c\in Y$ through which no nonconstant polynomial curve of degree at most $d$
in $Y$ passes. Indeed, $Y$ is the complement of the smooth hyperplane section
$D=\{w=0\}\cap\overline Y$ in the smooth Fermat hypersurface
$\overline Y=\{\sum z_i^k=w^k\}\subset\PP^k$. Adjunction gives
$K_{\overline Y}+D\simeq\mathcal O_{\overline Y}$, so $Y$ has logarithmic Kodaira dimension
zero~\cite{Iit77}. Hence $Y$ is not covered by images of the affine line~\cite{DK}. Polynomial
curves of degree at most $d$ form a family of finite type, so the points of $Y$ on nonconstant
such curves lie in a proper closed subset, and any $c$ outside it works.

Write $H_i(t)=c_i+\sum_{j=1}^db_{ij}t^j$. Let $f_e$ be the coefficient of $t^e$ in
$\sum_iH_i(t)^k$, for $1\le e\le kd$. The simultaneous zero fiber in the $kd$ variables
$b_{ij}$ consists only of the origin, by the choice of $c$. Each $f_e$ has weight $e$ when
$b_{ij}$ has weight $j$. Consequently $\C[b_{ij}]$ is finite over $\C[f_1,\dots,f_{kd}]$.
Indeed, the quotient by the $f_e$ is finite-dimensional, and homogeneous lifts of a spanning
set generate the whole ring over this subalgebra by induction on weight. The coefficient map is
therefore finite and its image is closed of dimension $kd$, hence all of $\A^{kd}$. Any nonzero
binary target can be dehomogenized at a point where it is nonzero and scaled to have constant
term one. Surjectivity supplies the $H_i$. Homogenizing and undoing the scaling completes the
proof of Theorem~\ref{thm:main}.

\section{Maximal versus generic rank}\label{sec:maxgen}

\begin{proof}[Proof of the Corollary]
By Theorem~\ref{thm:main}, $g_n(k,d)\le S_n(k,d)\le k^{n-1}$. For $s=g_n(k,d)$ the map
$R_d^s\to R_{kd}$, $(G_\nu)\mapsto\sum G_\nu^k$, is dominant, so $sN_d\ge N_{kd}$. Under
\eqref{eq:threshold} this forces $s\ge k^{n-1}$. The ratio
$N_{kd}/N_d=\prod_{j=1}^{n-1}(kd+j)/(d+j)$ increases with $d$, and each factor is at least
$k-\varepsilon$ with $\varepsilon=(k-1)(n-1)/(d+n-1)$. Bernoulli's inequality
$(k-\varepsilon)^{n-1}\ge k^{n-1}-(n-1)k^{n-2}\varepsilon$ gives the explicit bound. For $k=2$
the sum-of-squares map is constant on the orbits of the orthogonal group $O_s(\C)$, which acts
freely on linearly independent tuples when $s\le N_d$. Hence its image has dimension at most
$sN_d-\binom{s}{2}$, and the same argument applies with $s=2^{n-1}-1$.
\end{proof}

For $d<d_0(n,k)$ the maximal $k$-rank can exceed the generic one. Blekherman and
Teitler~\cite{BT15} proved that the maximal rank with respect to any irreducible nondegenerate
projective variety is at most twice the generic rank. Applied to the variety of $k$-th powers
of forms of degree $d$, this gives
\[
g_n(k,d)\le S_n(k,d)\le\min\bigl\{k^{n-1},\,2g_n(k,d)\bigr\}.
\]
For large $d$ the bound of Theorem~\ref{thm:main} is the stronger one, and for $d\ge d_0(n,k)$
it is sharp.

Binary forms show that the gap can be large. For $d=1$ the generic Waring rank of binary forms
of degree $k$ is $\lceil (k+1)/2\rceil$ by Sylvester's theorem, while the maximal Waring rank
is $k$~\cite{CS11}. For $d\ge 2$ we have $g_2(k,d)=\lceil (kd+1)/(d+1)\rceil$, which equals $k$
if and only if $d\ge k-1$. In that range Theorem~\ref{thm:main} gives $S_2(k,d)=g_2(k,d)=k$.
Below that range Theorem~\ref{thm:main} still gives $S_2(k,d)\le g_2(k,d)+1$ whenever
$k\le 2d+2$. The gap of one occurs: for $(k,d)=(4,2)$ the generic rank is $3$, but $xy^7$ is not
a sum of three fourth powers of quadratic forms~\cite{LORS19}, so $S_2(4,2)=4$. In the case
$(k,d)=(8,2)$ treated by Shitov, the generic rank is $\lceil 17/3\rceil=6$, so
$6\le S_2(8,2)\le 7$. Here the form $xy^{15}$, which was expected to have maximal rank, has
$8$-rank at most the generic value~\cite{Fer26}. In every case with $d\ge 2$ where $S_2(k,d)$ is
known or bounded as above, it exceeds $g_2(k,d)$ by at most one. The first case not covered is
$(k,d)=(7,2)$, where $g_2(7,2)=5$ and Theorem~\ref{thm:main} gives $S_2(7,2)\le 7$.

Ottaviani's conjecture predicts the generic $k$-rank, but no corresponding prediction for the
maximal $k$-rank is known, even for binary forms.

\begin{question*}
Determine $S_n(k,d)$. By the Corollary and~\cite{BT15}, the excess $S_n(k,d)-g_n(k,d)$
vanishes for $d\ge d_0(n,k)$ and never exceeds $g_n(k,d)$. Which forms attain the maximal
$k$-rank? Is $S_2(k,d)\le g_2(k,d)+1$ for all $k$ and all $d\ge 2$? In particular, is
$S_2(8,2)=6$ or $7$?
\end{question*}

\subsection*{Acknowledgments}
This project started after a talk by the second author at the Indo-Norwegian Conference
on Mathematical Structures in Computation, IIT Mumbai, November~30--December~4, 2026. The
authors are sincerely grateful to its organizers for their efforts and for the stimulating
research atmosphere. B.S.\ is grateful to Bruce Reznick, Giorgio Ottaviani, Ralf Fr\"oberg and
Samuel Lundqvist for many years of collaboration and discussions on Waring problems for forms. The results and proofs of this paper were mainly obtained by the AI system Astra~6.2.
Lemmas~\ref{lem:orbit}, \ref{lem:family}, \ref{lem:lift} and~\ref{lem:det},
Proposition~\ref{prop:maps}, and Theorem~\ref{thm:main} were formally verified in the Lean~4 proof
assistant with the Mathlib library. For binary forms with $k\ge 3$ the verification assumes the
existence of the point $c$ obtained from the logarithmic Kodaira dimension; the formalization was
produced with the assistance of Claude (Anthropic). The authors take full responsibility for the
content of this paper.

\subsection*{Data availability}
The Lean~4 formalization is available from the corresponding author upon request and will be
deposited in a public repository upon publication.

\bibliographystyle{amsplain}
\bibliography{references}

\end{document}